\documentclass[a4paper,12pt]{amsproc}

\usepackage{amssymb}
\usepackage{graphicx}
\usepackage{float}
\usepackage{amsmath}
\usepackage{array}
\usepackage{multirow}
\usepackage{mathrsfs}
\usepackage{textcomp}
\usepackage[bottom]{footmisc}
\usepackage{xcolor}
\usepackage{cite}

\newcolumntype{M}[1]{>{\raggedright}m{#1}}

\DeclareMathAlphabet{\mathpzc}{OT1}{pzc}{m}{it}

\newtheorem{theorem}{Theorem}[section]
\newtheorem{lemma}[theorem]{Lemma}

\theoremstyle{definition}
\newtheorem{definition}[theorem]{Definition}

\theoremstyle{remark}
\newtheorem{remark}[theorem]{Remark}

\numberwithin{equation}{section}

\allowdisplaybreaks[4]

\begin{document}

\null\vskip -1cm

\title{Semi-admissible toric resolution of Newton non-degenerate surface singularities}

\author{Christophe Eyral, Mutsuo Oka, \"Oznur Turhan}

\address{C. Eyral, Institute of Mathematics, Polish Academy of Sciences, ul. \'Sniadeckich 8, 00-656 Warsaw, Poland}  
\email{cheyral@impan.pl} 

\address{M. Oka, Emeritus Professor, Tokyo Institute of Technology, 2-12-1 Ohokayama, Meguro-ku, Tokyo 152-8551, Japan}   
\email{okamutsuo@gmail.com}

\address{\"O. Turhan, Institute of Mathematics, Polish Academy of Sciences, ul. \'Snia\-deckich~8, 00-656 Warsaw, Poland} 
\email{oturhan@impan.pl}

\thanks{}



\begin{abstract}
Toric resolutions of Newton non-degenerate functions and surfaces with isolated singularities based on subdivisions of the dual Newton diagram---known as \emph{admissible} subdivisions---typically produce non-compact exceptional divisors in the non-convenient case, thereby introducing unnecessary blow-ups in the resolution of the surface singularity. In the present paper, we introduce a new subdivision procedure, which we refer to as the \emph{semi-admissible subdivision procedure}, that overcomes this drawback and is still well-suited to effective computations.
\end{abstract}

\maketitle

\markboth{C. Eyral, M. Oka, \"{O}. Turhan}{Semi-admissible toric resolution}

%%%%%%%%%%%%%%%%%%%%%%%%%%%%%%%%%%%%%%%%%%%%%%%%%%%%%%%%%%%%%%%%%%%%%%%%%%%%%%%%%%%%%%%%%%%%%
\section{Introduction}
%%%%%%%%%%%%%%%%%%%%%%%%%%%%%%%%%%%%%%%%%%%%%%%%%%%%%%%%%%%%%%%%%%%%%%%%%%%%%%%%%%%%%%%%%%%%%

This paper addresses a classical problem in the toric resolution of singularities. Let $f(x,y,z)$ be a polynomial function in three complex variables satisfying $f(\mathbf{0})=0$ and having an isolated critical point at the origin $\mathbf{0}\in\mathbb{C}^3$. It is well known that if $f$ is Newton non-degenerate in the standard sense of Kouchnirenko \cite{K}, then there exists a suitable regular simplicial cone subdivision of its dual Newton diagram---called an \emph{admissible} subdivision---such that the associated toric modification provides a good resolution of both the function $f$ and the surface $V(f):=f^{-1}(0)$ (see \cite{O1}). Such an admissible subdivision is constructive, and hence, particularly well-suited to explicit calculations. However, when $f$ is not convenient (that is, when its monomial expansion fails to contain at least one of the pure-power monomials $x^{\nu_1}$, $y^{\nu_2}$, or~$z^{\nu_3}$, with non-zero coefficient), this admissible toric modification typically introduces non-compact exceptional divisors, thereby giving rise to unnecessary blow-ups in the resolution of the surface singularity. 

In the present paper, we introduce a new type of subdivision, closely related to the classical admissible one, which we shall henceforth refer to as a \emph{semi-admissible} subdivision. Although it is no longer a subdivision of the dual Newton diagram, it ensures that the associated toric modification still provides a good resolution of both the function and the surface, while also featuring only compact exceptional divisors. Moreover, as in the admissible case, the proposed subdivision is still constructive and well-suited to effective computations.

%%%%%%%%%%%%%%%%%%%%%%%%%%%%%%%%%%%%%%%%%%%%%%%%%%%%%%%%%%%%%%%%%%%%%%%%%%%%%%%%%%%%%%%%%%%%%
\section{The setting}
%%%%%%%%%%%%%%%%%%%%%%%%%%%%%%%%%%%%%%%%%%%%%%%%%%%%%%%%%%%%%%%%%%%%%%%%%%%%%%%%%%%%%%%%%%%%%

Let $f(x,y,z)$ be a non-constant polynomial function in three complex variables such that $f(\mathbf{0})=0$ and $f$ has an \emph{isolated critical point} at the origin $\mathbf{0}\in \mathbb{C}^3$. In particular, this implies that the Newton boundary $\Gamma(f)$ of $f$ (i.e., the union of the compact faces of the Newton polyhedron $\Gamma_{+}(f)$ of $f$) intersects each coordinate plane of $\mathbb{R}^3_+$. We assume that $f$ is \emph{not convenient}, that is, $\Gamma(f)$ fails to intersect at least one of the coordinate axes of $\mathbb{R}^3_+$. Suppose, for example, that $f$ contains no monomial of the form $z^{\nu_3}$, up to a nonzero coefficient. Then the boundary $\partial\Gamma_{+}(f)$ of the Newton polyhedron $\Gamma_{+}(f)$---consisting of the Newton boundary $\Gamma(f)$ together with all non-compact proper faces of $\Gamma_{+}(f)$---contains a non-compact $2$-dimensional face $\Delta^{\infty}$ which is parallel to the axis of $\mathbb{R}^3_+$ spanned by $e_3:=(0,0,1)$, but not parallel to either of the coordinate planes spanned by $\{e_1,e_3\}$ and by $\{e_2,e_3\}$, where $e_1:=(1,0,0)$ and $e_2:=(0,1,0)$. 
Let $R={}^t(b,a,0)\in \mathbb{N}^2_{>0}\times\{0\}$ denote the primitive weight vector associated with this face (i.e., $\Delta(R)=\Delta^{\infty}$)\footnote{By convention, weight vectors are represented as column vectors. Given a weight vector $Q={^t}(q_1,q_2,q_3)\in\mathbb{N}^3$, we denote by $\Delta(Q,f)$ the face of $\Gamma(f)$ defined by
\begin{equation*}%\label{defdqelq}
\Delta(Q,f):=\Big\{\nu=(\nu_1,\nu_2\nu_3)\in\Gamma_{\! +}(f)\, ;\, \sum_{i=1}^3 \nu_i q_i=d(Q,f)\Big\}, 
\end{equation*} 
where $d(Q,f)$ is the minimal value of the linear map $\nu\in\Gamma_{\! +}(f)\mapsto \sum_{i=1}^3 \nu_i q_i$.
When there is no ambiguity, we write $\Delta(Q)$ and $d(Q)$ instead of $\Delta(Q,f)$ and $d(Q,f)$.}, and let $\Delta:=\Delta(R)\cap \Gamma(f)$ be the compact edge (i.e., the compact $1$-dimensional face) of $\Gamma(f)$ contained in $\Delta(R)$. Finally, let $\Delta(P)$ denote the compact $2$-dimensional face of $\Gamma(f)$ containing $\Delta$, where $P={}^t(p,q,r)$ is a primitive weight vector.

The following lemma describes the endpoints of the edge $\Delta$. It is a consequence of the assumption that the singularity of $f$ at the origin is isolated. Hereafter, we identify the integral point $(\nu_1,\nu_2,\nu_3)\in\Gamma_+(f)\subseteq\mathbb{R}_+^3$ with the monomial $x^{\nu_1} y^{\nu_2} z^{\nu_3}$.

\begin{lemma}\label{lemma21}
The endpoints $A$ and $B$ of $\Delta$ lie respectively in the coordinate planes of $\mathbb{R}^3_+$ spanned by $\{e_1,e_3\}$ and by $\{e_2,e_3\}$, that is, $A=(a,0,d)\equiv x^a z^d$ and $B=(0,b,c)\equiv y^b z^c$. Moreover we have either $a=1$ or $b=1$.
\end{lemma}

\begin{proof}
Since $f$ has an isolated singularity at $\mathbf{0}$ and has no term of the form $z^{\nu_3}$, it must contain a term either of the form $xz^d$ or of the form $yz^c$. Indeed, suppose this is not the case. Then, since $\Gamma(f)$ intersects every coordinate plane, $f$ must include monomials of the form $x^{a}z^{d}$ and $y^{b}z^{c}$ with $a,b \geq 2$. However, in this situation every point of the form $(0,0,z)$ is a singular point of the surface $V(f):=f^{-1}(0)\subseteq\mathbb{C}^3$, contradicting the assumption that the singularity at the origin is isolated.

Thus, assume for instance that $f$ contains a monomial of the form $yz^c$, and suppose further that $c$ is the smallest such exponent among all monomials of this type that appear in $f$. Then $B=(0,1,c)$ and the coordinate of $A$ along the $e_2$-axis must be less than $1$, which leaves only the possibility that $A = x^ay^0 z^d=x^az^d$.
\end{proof}

Hereafter we shall assume for instance that $b=1$, so that $R={}^t(1,a,0)$.

\begin{remark}
The above discussion applies verbatim if $f$ contains no monomials of one or more of the forms $x^{\nu_1}$, $y^{\nu_2}$ and $z^{\nu_3}$.
\end{remark}

%%%%%%%%%%%%%%%%%%%%%%%%%%%%%%%%%%%%%%%%%%%%%%%%%%%%%%%%%%%%%%%%%%%%%%%%%%%%%%%%%%%%%%%%%%%%%
\section{The definitions of good resolutions of functions and surfaces}
%%%%%%%%%%%%%%%%%%%%%%%%%%%%%%%%%%%%%%%%%%%%%%%%%%%%%%%%%%%%%%%%%%%%%%%%%%%%%%%%%%%%%%%%%%%%%

Let $B_\varepsilon$ denote the open ball centered at $\mathbf{0}\in\mathbb{C}^3$ with radius $\varepsilon>0$, chosen sufficiently small so that the origin is the only critical point of $f$ in $B_\varepsilon$. Put $V_\varepsilon(f):=f^{-1}(0)\cap B_\varepsilon$.

\begin{definition}[see, e.g., \mbox{\cite[Chap.~I, Definitions (2.6) and (5.1.1), and Chap.~III, \S 6]{O1}}]\label{Def22}
We say that a proper map $\pi \colon X \rightarrow B_\varepsilon$, where $X$ is a $3$-dimensional complex analytic manifold, is a \emph{good resolution of the function} $f$ if it satisfies the following three conditions:
\begin{enumerate}
    \item [(i)] the restriction $\pi: X\setminus \pi^{-1}(V_\varepsilon(f)) \rightarrow B_\varepsilon\setminus V_\varepsilon(f)$ is a biholomorphism;
    \item [(ii)] the strict transform $\tilde{V}_\varepsilon(f):=\overline{\pi^{-1}(V_\varepsilon(f)\setminus \{\mathbf{0}\})}$ is non-singular;
    \item [(iii)] for any point $\mathbf{p}\in\pi^{-1}(V_\varepsilon(f))$, there exists a local coordinate system  $(u,v,w)$ near $\mathbf{p}$ such that the pull-back $\pi^*f:=f\circ\pi$ is a monomial, up to multiplication by a nowhere-vanishing holomorphic function~$h(u,v,w)$; that is,
\begin{equation*}
f\circ\pi=h\cdot u^{\nu_1}v^{\nu_2}w^{\nu_3}.
\end{equation*}
In other words, $\pi^{-1}(V_\varepsilon(f))$ has only normal crossing singularities.
\end{enumerate}
We say that $\pi$ is a \emph{good resolution of the surface} $V_\varepsilon(f)$ if, in addition to the above conditions, the following requirement is satisfied:
\begin{enumerate}
\item [(iv)]
the restriction $\pi \colon \tilde{V}_\varepsilon(f) \setminus \pi^{-1}(\mathbf{0}) \rightarrow V_\varepsilon(f)\setminus \{\mathbf{0}\}$ is a biholomorphism.
\end{enumerate}
\end{definition}

%%%%%%%%%%%%%%%%%%%%%%%%%%%%%%%%%%%%%%%%%%%%%%%%%%%%%%%%%%%%%%%%%%%%%%%%%%%%%%%%%%%%%%%%%%%%%
\section{The construction of the semi-admissible subdivision}\label{const-sas}
%%%%%%%%%%%%%%%%%%%%%%%%%%%%%%%%%%%%%%%%%%%%%%%%%%%%%%%%%%%%%%%%%%%%%%%%%%%%%%%%%%%%%%%%%%%%%

Let $N^+$ denote the subset of non-negative\footnote{A vector is said to be \emph{non-negative} if all its components are non-negative.} weight vectors in the dual vector space  of~$\mathbb{R}^3$.  In what follows, any convex polyhedral cone subdivision of $N^+$ is identified with its projection onto the affine plane defined by $x+y+z=1$. 

Following \cite[Chap.~II, \S 1 and Chap.~III, Definitions (3.1.1) and~(3.1.3)]{O1}, we say that  a simplicial cone subdivision of $N^+$ is \emph{admissible} if it is a simplicial cone subdivision of the dual Newton diagram $\Gamma^*(f)$ of~$f$. A simplicial cone belonging to an admissible subdivision is called an \emph{admissible cone}. 

It is well known that if $f$ is Newton non-degenerate, then there exists a \emph{small regular}\footnote{A simplicial cone subdivision $\Xi$ of $N^+$ is said to be \emph{regular} if for any cone $\sigma\in\Xi$, we have $\vert\det(\sigma)\vert=1$ (see \cite[Chap.~II, \S 1]{O1}). It is said to be \emph{small} if for any vertex $Q \in \Xi$ with $Q \neq e_i$ for $1 \leq i \leq 3$, we have $d(Q,f)>0$ (see {\cite[Chap.~III, Definition--Proposition (3.2)]{O1}}).} \emph{admissible subdivision} such that the corresponding toric modification $\pi\colon X \rightarrow B_\varepsilon$ provides a good resolution of both the function $f$ and the surface $V_\varepsilon(f)$ (see \cite[Chap.~III, Proposition (3.3) and Theorems (3.4) and (6.2)]{O1}). However, when $f$ is not convenient, $\pi$ has \emph{non-compact} exceptional divisors, resulting in unnecessary blow-ups in the resolution of the surface singularity. 

Our main objective is to overcome this undesirable feature by introducing a new subdivision, denoted henceforth by $\Sigma$. Although $\Sigma$ is no longer a subdivision of the dual Newton diagram, the associated toric modification still provides a good resolution of both the function and the surface, while ensuring furthermore that all exceptional divisors are compact. The key idea behind the construction of $\Sigma$ is to delete the vertices of $\Gamma^*(f)$ lying on the ``boundary cones'' $\texttt{Cone}(e_i,e_j)$ for $i\neq j$---which give rise to non-compact exceptional divisors---and replace them with suitably chosen ``interior'' vertices.

\begin{figure}[t]
  \centering
  \begin{minipage}{0.45\textwidth}
  \vspace{0cm}
    \centering
    \includegraphics[width=.5\linewidth]{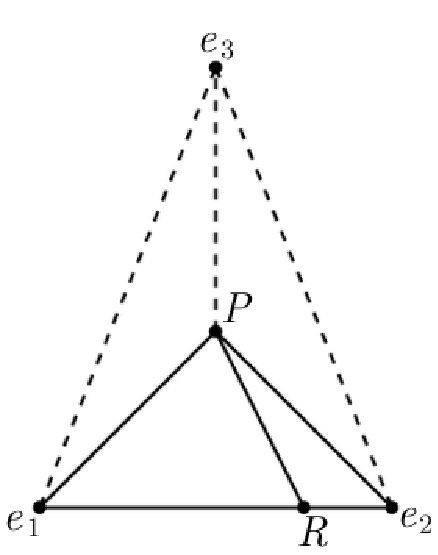}
    \caption{ }
    \label{Fig.1}
    
  \end{minipage}
  \hfill
  \begin{minipage}{0.45\textwidth}
  \vspace{0cm}
    \centering
    \includegraphics[width=.5\linewidth]{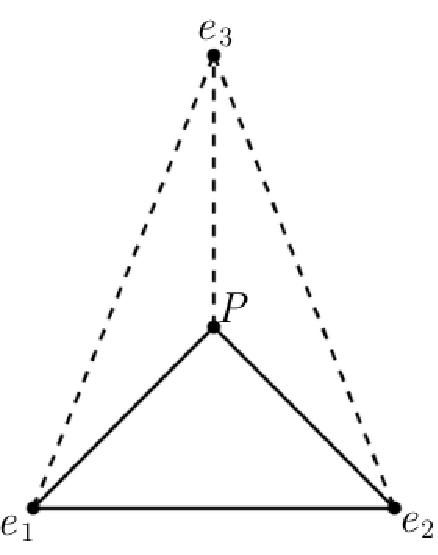}
    \caption{ }
    \label{Fig.2}
  \end{minipage}
\end{figure}

More precisely, consider the polyhedral cone $\texttt{Cone}(e_1,e_2,P)$ of $N^+$ generated by $e_1$, $e_2$ and $P$, together with the subcones $\texttt{Cone}(e_1,P,R)$ and $\texttt{Cone}(e_2,P,R)$, as indicated by the solid lines in Figure~\ref{Fig.1}. 
By the convexity of the polyhedral decomposition of $\Gamma^*(f)$, the interiors\footnote{By definition, the \emph{interior} of a $d$-dimensional simplicial cone $C$, denoted by $\text{int}(C)$, is the cone itself minus its $(d-1)$-dimensional faces.} of $\texttt{Cone}(e_1,P,R)$ and $\texttt{Cone}(e_2,P,R)$---whether or not they belong to $\Gamma^*(f)$---do not contain any vertex of $\Gamma^*(f)$.
Moreover, 
\begin{equation}\label{rel1}
\det(R,P)=r=\det(e_1,e_2,P),
\end{equation}
where $\det(R,P)$ denote the greatest common divisor of all $(2\times 2)$-minors of the $(3\times 2)$-matrix whose columns are the vectors $R$ and $P$ (see \cite[Chap.~II, \S 1]{O1}).
Indeed, since $B \equiv yz^c$ and $A\equiv x^az^d$ lie in $\Delta \subseteq \Delta(P)$, we have
\begin{equation}\label{cr}
d(P)=q+cr=ap+dr,
\end{equation}
and therefore
\begin{equation*}
\det(R,P)=\gcd(q-ap,r,ar)=\gcd((d-c)r,r,ar)=r=\det(e_1,e_2,P).
\end{equation*}

The construction of our subdivision $\Sigma$ starts by subdividing $\texttt{Cone}(e_1,e_2,P)$. Here, we consider two cases, depending on whether $r=1$ or $r>1$.

If $r=1$, then we delete the vertex $R$ of $\Gamma^*(f)$ and take $\texttt{Cone}(e_1,e_2,P)$ as a cone of $\Sigma$ (see Figure~\ref{Fig.2}). Since this cone is regular, this choice is suitable. We point out, however, that $\texttt{Cone}(e_1,e_2,P)$ is not admissible.

\begin{figure}[t]
  \centering
  \begin{minipage}{0.45\textwidth}
    \centering
    \includegraphics[width=.5\linewidth]{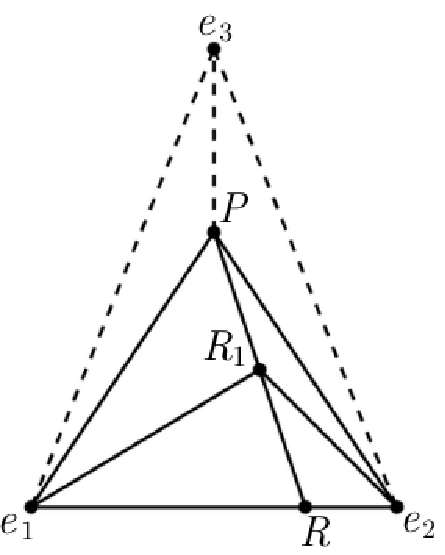}
    \caption{ }
    \label{Fig.3}
  \end{minipage}
  \hfill
  \begin{minipage}{0.45\textwidth}
    \centering
    \includegraphics[width=.5\linewidth]{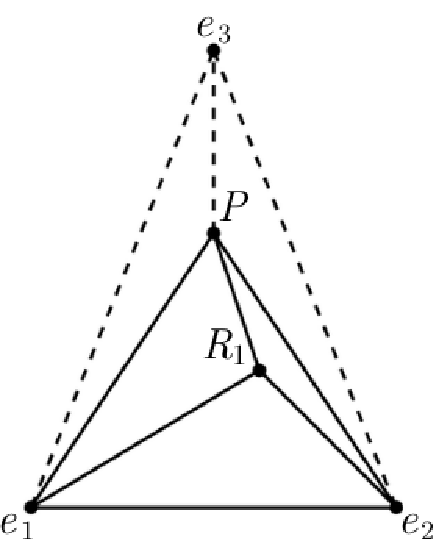}
    \caption{ }
    \label{Fig.4}
  \end{minipage}
\end{figure}

Suppose now that $r>1$. In this case, $\texttt{Cone}(e_1,e_2,P)$ is not regular. However, by the subdivision principle (see \cite[Chap.~II, Lemma~(2.1)]{O1}), there exists a unique integral weight vector $R_1\in\texttt{Cone}(R,P)$ such that $\det(R,R_1)=1$ and $\det(R_1,P)<r$. More precisely, we can write
\begin{equation*}
R_1=(P+r_1R)/r
\end{equation*}
where $r_1$ is a positive integer satisfying $1\leq r_1<r$ and $\det(R_1,P)=r_1$ (see Figure~\ref{Fig.3}).
We then observe that
\begin{equation*}
\det(e_1,e_2,R_1)=
\begin{vmatrix}
    1 & 0 & (p+r_1)/r\\
    0 & 1 & (q+r_1a)/r\\
    0 & 0 & 1
\end{vmatrix}=1,
\end{equation*}
that is, $\texttt{Cone}(e_1,e_2,R_1)$ is regular. Thus, as in the case $r=1$, we remove the vertex $R$ from $\Gamma^*(f)$ and take $\texttt{Cone}(e_1,e_2,R_1)$ as a cone of $\Sigma$ (see Figure~\ref{Fig.4}). Although this cone is not admissible, its two faces $\texttt{Cone}(e_1,R_1)$ and $\texttt{Cone}(e_2,R_1)$ are both admissible. (Indeed, since $\Delta(R_1)=\Delta$, we have $\Delta(e_1)\cap\Delta(R_1)=B\equiv yz^c$ and $\Delta(e_2)\cap\Delta(R_1)=A\equiv x^az^d$.)

We now proceed with an \emph{admissible} subdivision of the complement
\begin{equation*}
\texttt{Cone}(e_1,e_2,P)\setminus \text{int}(\texttt{Cone}(e_1,e_2,R_1)),
\end{equation*}
distinguishing two new cases, according to whether $r_1=1$ or $r_1>1$.

\begin{figure}[b]
  \centering
  \begin{minipage}{0.47\textwidth}
    \centering
    \includegraphics[width=.7\linewidth]{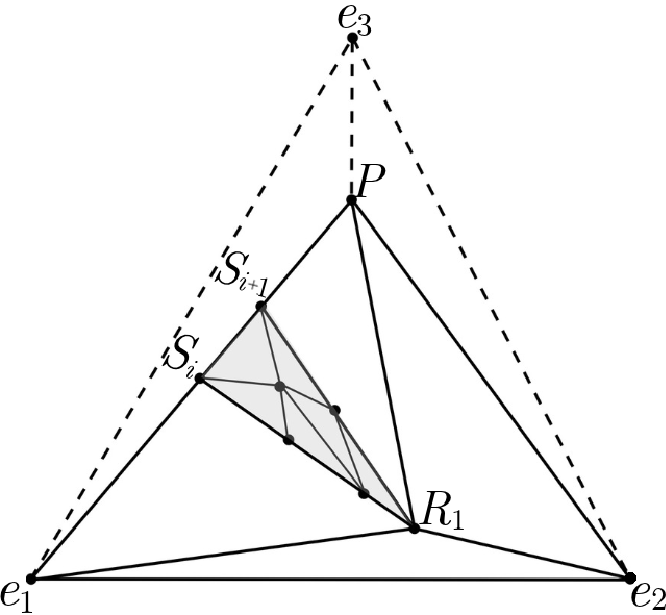}
    \caption{ }
    \label{Fig.5}
  \end{minipage}
  \hfill
  \begin{minipage}{0.47\textwidth}
    \centering
    \includegraphics[width=.7\linewidth]{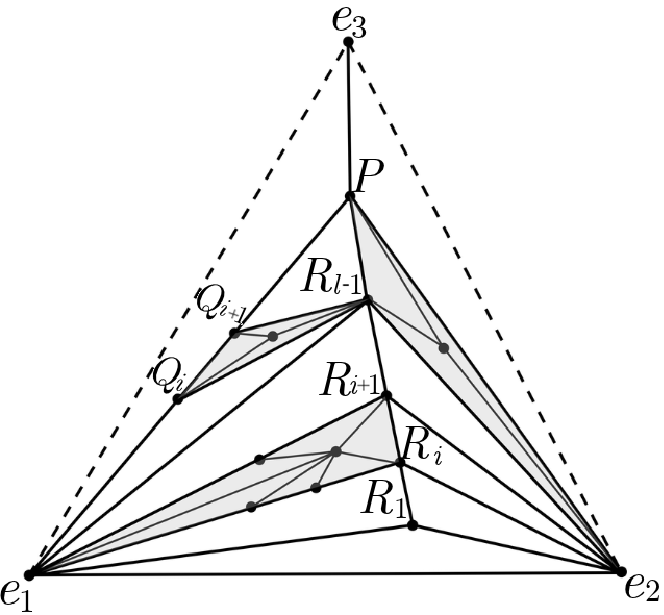}
    \caption{ }
    \label{Fig.6}
  \end{minipage}
\end{figure}

First, suppose that $r_1=1$. In this case, $\texttt{Cone}(e_2,P,R_1)$ is regular, and we take it as a cone of $\Sigma$. On the other hand, the cones $\texttt{Cone}(e_1,P)$ and $\texttt{Cone}(e_1,P,R_1)$ are, in general, not regular (unless $a=1$). We therefore need to subdivide $\texttt{Cone}(e_1,P,R_1)$ further in order to obtain a regular admissible subdivision. This can be achieved as follows.
By \cite[Chap.~II, Lemma~(2.1)]{O1}, $\texttt{Cone}(e_1,P)$ admits a regular admissible subdivision 
\begin{equation*}
e_1=S_1,S_2,\ldots,S_k=P,
\end{equation*}
and, by \cite[Chap.~II, Lemma~(2.5)]{O1}, each cone $\texttt{Cone}(R_1,S_i,S_{i+1})$, for $1\leq i\leq k-1$, admits one as well. Such a subdivision is illustrated in the grey-shaded region of Figure~\ref{Fig.5}.

Now suppose that $r_1>1$. In contrast to the previous case, $\texttt{Cone}(e_2,P,R_1)$ is no longer regular, although $\texttt{Cone}(e_2,P)$ remains regular. (Indeed, since $P$ is primitive, relation~\eqref{cr} yields $\det(e_2,P)=\gcd(-p,r)=1$, whereas $|\det(e_2,P,R_1)|=r_1>1$.)
Nevertheless, by \cite[Chap.~II, Lemma~(2.1)]{O1} again, both $\texttt{Cone}(R_1,P)$ and $\texttt{Cone}(e_1,P)$ admit regular admissible subdivisions 
\begin{equation*}
R_1,R_2,\ldots,R_\ell=P
\quad\text{and}\quad
e_1=Q_1,Q_2,\ldots,Q_m=P,
\end{equation*}
respectively, and by \cite[Chap.~II, Lemma~(2.5)]{O1}, each of the following cones admits one as well:
\begin{align*}
& \bullet \texttt{Cone}(e_j,R_i,R_{i+1}) \text{ for }  1\leq j\leq 2 \text{ and } 1\leq i\leq \ell-2,\\
& \bullet \texttt{Cone}(Q_{i},Q_{i+1},R_{\ell-1}) \text{ for }  1\leq i\leq m-1,\\
& \bullet \texttt{Cone}(e_2,P,R_{\ell-1}).
\end{align*}
Such subdivisions resemble those depicted in the grey-shaded region of Figure \ref{Fig.6}.

In the end, if $r>1$---regardless of whether $r_1=1$ or $r_1>1$---we obtain a regular admissible subdivision of the complement 
\begin{equation*}
\texttt{Cone}(e_1,e_2,P)\setminus \text{int}(\texttt{Cone}(e_1,e_2,R_1))
\end{equation*}
as desired (see \cite[Chap.~II, Lemma (2.6)]{O1}).

Now, if there are additional edges arising from other non-compact faces of $\Gamma_+(f)$---there are at most three such edges\footnote{More precisely, if $f$ contains no monomial of the form $y^{\nu_2}$ (respectively, $x^{\nu_1}$), then $\partial\Gamma_+(f)$ contains a non-compact two-dimensional face parallel to the axis of $\mathbb{R}^3_+$ generated by $e_2$ (respectively, $e_1$), but not parallel to either of the coordinate planes spanned by $\{e_1,e_2\}$ and $\{e_2,e_3\}$ (respectively, by $\{e_1,e_2\}$ and $\{e_1,e_3\}$).}---then we repeat the same procedure to each of them.

On the other hand, if $f$ contains a monomial of the form $y^{\nu_2}$ (respectively, $x^{\nu_1}$), then we simply subdivide $\texttt{Cone}(e_1,e_3,P)$ (respectively, $\texttt{Cone}(e_2,e_3,P)$) into a regular admissible subdivision by applying the subdivision principle.

Putting all these constructions together, we obtain a (non-admissible) regular simplicial cone subdivision $\Sigma$ of $N^+$, which we shall henceforth call a regular \emph{semi-admissible} subdivision associated with the dual Newton diagram $\Gamma^*(f)$.

Furthermore, since $d(P,f)>0$ and $d(R_1,f)=(q+cr+r_1a)/r>0$, we may assume that this subdivision is \emph{small}. Indeed, by \cite[Chap.~III, Proposition (3.3)]{O1}, we may assume the subdivision is small on its ``admissible part''. On the ``non-admissible part'', which reduces to $\texttt{Cone}(e_1,e_2,R_1)$ (and possibly two additional such cones if there are other non-compact faces), this condition holds immediately since $d(R_1,f)>0$.

%%%%%%%%%%%%%%%%%%%%%%%%%%%%%%%%%%%%%%%%%%%%%%%%%%%%%%%%%%%%%%%%%%%%%%%%%%%%%%%%%%%%%%%%%%%%%
\section{The main result}\label{sect-fr}
%%%%%%%%%%%%%%%%%%%%%%%%%%%%%%%%%%%%%%%%%%%%%%%%%%%%%%%%%%%%%%%%%%%%%%%%%%%%%%%%%%%%%%%%%%%%%

The semi-admissible subdivision developed in Sect.~\ref{const-sas} yields the following theorem.

\begin{theorem}\label{mt1}
Assume that $f(x,y,z)$ is a non-convenient Newton non-degenerate polynomial function with an isolated singularity at the origin. Then the toric modification $\pi\colon X \rightarrow B_\varepsilon$ associated with the small regular semi-admissible subdivision $\Sigma$ constructed in Sect.~\ref{const-sas} is a good resolution of the function $f$ and the surface $V(f)$. Moreover, since all the vertices of $\Sigma$ are positive\footnote{A vertex of $\Sigma$ is called \emph{positive} if all its components are positive.}, $\pi$ has only compact exceptional divisors.
\end{theorem}

\begin{proof}
We give the proof for $r>1$, since the case $r=1$ can be treated in the same way.
Without loss of generality, we may also assume that $\texttt{Cone}(e_1,e_2,R_1)$ is the unique non-admissible cone of $\Sigma$.

First, we observe that, by \cite[Chap.~III, Theorem~(3.4)]{O1}, the strict transform $\tilde V(f)$ is smooth and intersects the relevants exceptional divisors transversely in any toric chart $\mathbb{C}_{\tau}$, where $\tau$ is an \emph{admissible} cone. Thus, to prove the theorem, it suffices to verify that $\tilde V(f)$ is smooth and transversely meets the exceptional divisor $\hat E(R_1)$ associated with $R_1$ in the toric chart $\mathbb{C}_{\sigma}$ corresponding to the unique \emph{non-admissible} cone $\sigma:=\texttt{Cone}(e_1,e_2,R_1)$. (For the definition of $\hat E(R_1)$, we refer the reader to \cite[Chap.~II,~\S 1]{O1}.)  

Let $(u,v,w)$ denote the coordinates on $\mathbb{C}_{\sigma}$. As a matrix, $\sigma$ is given by
\begin{equation*}
\sigma=
\begin{pmatrix}
1 & 0 & (p+r_1)/r \\
0 & 1 & (q+r_1a)/r \\
0 & 0 & 1
\end{pmatrix}.
\end{equation*}
Thus, in these coordinates, the map $\pi$ takes the form
\begin{equation*}
\pi(u,v,w)=(uw^{(p+r_1)/r},vw^{(q+r_1a)/r},w).
\end{equation*}
The strict transform $\tilde V(f)$ is defined by the polynomial
\begin{equation*}
\tilde f(u,v,w):=f(\pi(u,v,w))/w^{d(R_1)},
\end{equation*}
and $E(R_1):=\hat E(R_1)\cap\tilde V(f)$ is given (in $\hat E(R_1)$) by
\begin{equation*}
\tilde f_{R_1}(u,v,w):=f_{R_1}(\pi(u,v,w))/w^{d(R_1)}.
\end{equation*}
Here, $f_{R_1}$ is the sum of the monomials of $f$ lying on the face $\Delta(R_1)=\Delta$. Note that $\tilde f_{R_1}$ is a polynomial of the variables $u$ and $v$, and
\begin{equation*}
\tilde f(u,v,w)\equiv\tilde f_{R_1}(u,v,w)\mod (w)\mathbb{C}[u,v,w].
\end{equation*}
Since $f_{R_1}=x^az^d+yz^c$ (up to non-zero coefficients), we have 
\begin{equation*}
f_{R_1}(\pi(u,v,w))=(uw^{(p+r_1)/r})^aw^d+(vw^{(q+r_1a)/r})w^c=(u^a+v)w^{d(R_1)},
\end{equation*}
so that $\tilde f_{R_1}=u^a+v$, and therefore
\begin{align*}
\tilde f(u,v,w)\equiv u^a+v\mod (w)\mathbb{C}[u,v,w].
\end{align*}
This expression shows at once that $\tilde V(f)$ is smooth and intersects $\hat E(R_1)$ transversely.
\end{proof}

\begin{remark}
Since $\sigma$ is not admissible, the intersection
$\Delta(e_1)\cap\Delta(e_2)\cap\Delta(R_1)$ is empty, and hence,
$\tilde f(u,v,w)$ has no constant term. However, it contains the linear
term $v$, which by itself suffices to establish the desired smoothness.
\end{remark}

\begin{figure}[b]
    \centering
    \includegraphics[width=.45\linewidth]{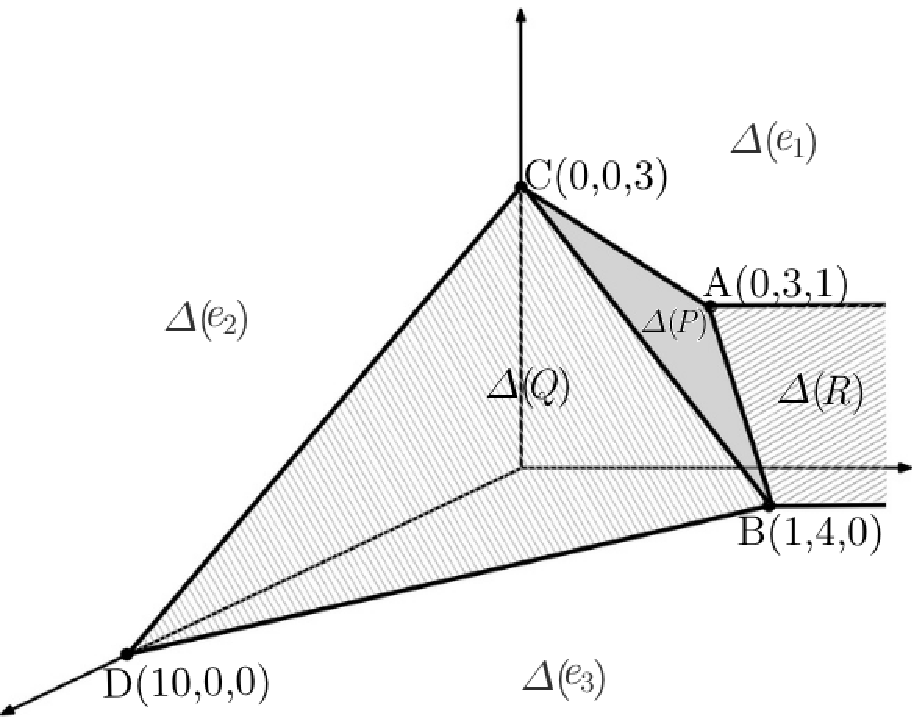}
    \caption{ }
    \label{Fig.7} 
\end{figure}

%%%%%%%%%%%%%%%%%%%%%%%%%%%%%%%%%%%%%%%%%%%%%%%%%%%%%%%%%%%%%%%%%%%%%%%%%%%%%%%%%%%%%%%%%%%%%%%%
\section{An example}
\begin{figure}[t]
  \centering
  \begin{minipage}{0.45\textwidth}
    \centering
    \includegraphics[width=.65\linewidth]{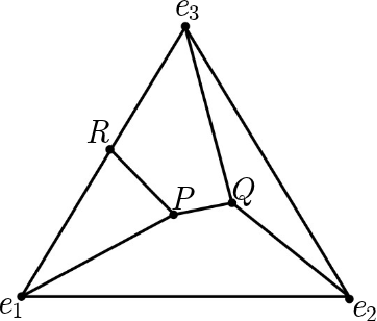}
		\caption{ }
    \label{Fig.8}
    \hfill
  \end{minipage}
  \hfill
  \begin{minipage}{0.45\textwidth}
    \centering
    \includegraphics[width=.65 \linewidth]{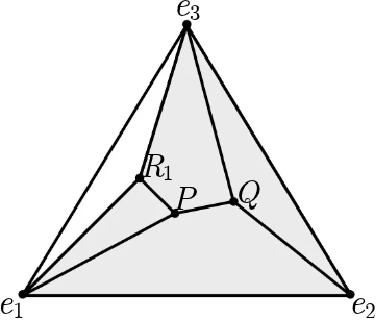}
		\caption{ }
    \label{Fig.9}
    \hfill 
  \end{minipage} 
\end{figure}

%%%%%%%%%%%%%%%%%%%%%%%%%%%%%%%%%%%%%%%%%%%%%%%%%%%%%%%%%%%%%%%%%%%%%%%%%%%%%%%%%%%%%%%%%%%%%%%%
Consider the polynomial 
\begin{equation*}
f(x,y,z):=x^{10}+xy^4+z^3+zy^3. 
\end{equation*}
Clearly $f$ is not convenient, and we readily verify that it is Newton non-degenerate and has an isolated singularity at $\mathbf{0}$. Its Newton boundary $\Gamma(f)$ has two $2$-dimensional faces $\Delta(P)$ and $\Delta(Q)$, corresponding to the triangles $ABC$ and $BCD$ in Figure \ref{Fig.7}. Here, $P={}^t(1,2,3)$ and $Q={}^t(12,27,40)$. In addition to $\Gamma(f)$, the boundary $\partial \Gamma_+(f)$ of the Newton polyhedron $\Gamma_+(f)$ also contains a non-compact face $\Delta(R)$, where $R={}^t(1,0,1)$, which is parallel to the axis spanned by $e_2$. Both $\Gamma(f)$ and $\partial \Gamma_+(f)$ are shown in Figure~\ref{Fig.7}. The dual Newton diagram $\Gamma^*(f)$ consists of four $3$-dimensional convex polyhedral cones, namely
\begin{align*}
\texttt{Cone}(e_2,e_3,Q),\
\texttt{Cone}(e_1,P,R),\
\texttt{Cone}(e_1,e_2,P,Q),\
\texttt{Cone}(e_3,P,Q,R),
\end{align*}
(see Figure~\ref{Fig.8}). As in Sect.~\ref{const-sas}, we replace $R$ with $R_1=(P+R)/2={}^t(1,1,2)$, and we consider the small regular semi-admissible subdivision $\Sigma$ of $N^+$ consisting of the non-admissible regular cone $\texttt{Cone}(e_1,e_3,R_1)$ together with the cones arising from a regular admissible subdivision of the complement
\begin{align*}
\texttt{Cone}(e_1,e_2,e_3)\setminus\texttt{Cone}(e_1,e_3,R_1)
\end{align*}
corresponding to the grey-shaded region in Figure~\ref{Fig.9}.

Then, we consider the toric modification $\pi\colon X\to B_\varepsilon$ associated with this subdivision $\Sigma$. As explained in the proof of Theorem \ref{mt1}, it suffices to verify that $\tilde V(f)$ is smooth and meets  $\hat E(R_1)$  transversely in the toric chart $\mathbb{C}_{\sigma}$ corresponding to the unique non-admissible cone $\sigma:=\texttt{Cone}(e_1,e_3,R_1)$. Let $(u,v,w)$ denote the coordinates on $\mathbb{C}_{\sigma}$. As a matrix, $\sigma$ is given by
\begin{equation*}
\sigma=
\begin{pmatrix}
1 & 0 & 1 \\
0 & 0 & 1 \\
0 & 1 & 2
\end{pmatrix}.
\end{equation*}
Thus, in these coordinates, the map $\pi$ takes the form $\pi(u,v,w)=(uw,w,vw^2)$, so that the strict transform $\tilde V(f)$ is given by 
\begin{align*}
\tilde f(u,v,w) & :=u+v+u^{10}w^5+v^3w.
\end{align*}
This implies that $\tilde V(f)$ is smooth and intersects $\hat E(R_1)$ transversely, as desired.

%%%%%%%%%%%%%%%%%%%%%%%%%%%%%%%%%%%%%%%%%%%%%%%%%%%%%%%%%%%%%%%%%%%%%%%%%%%%%%%%%%%%%%%%%%%%%
\bibliographystyle{amsplain}

\end{document}